\documentclass[12pt,reqno]{amsart}
\usepackage[a4paper,margin=2.5cm,top=2.5cm,bottom=2.5cm,centering,headheight=3ex,headsep=4ex,vcentering]{geometry}

\usepackage{amssymb,amsmath,amsthm}
\usepackage{xcolor}

\newcommand{\congreserve}{1em}
\ExplSyntaxOn
\seq_new:N \acParts   \tl_new:N \acLHS    \tl_new:N \acBody
\tl_new:N  \acTerm    \tl_new:N \acLine   \int_new:N \acDepth
\dim_new:N \acWidth   \box_new:N \acBox   \bool_new:N \acWide
\cs_new:Npn \acMeasure #1 { \hbox_set:Nn \acBox { \mathsurround=0pt $\displaystyle #1$ } }
\cs_new:Npn \acSign #1 { \mathord{#1}\mskip\medmuskip }
\cs_new:Npn \acSave {
  \tl_put_right:Nx \acBody { { \exp_not:V \acLine } } \tl_clear:N \acLine }
\cs_new:Npn \acAdd {
  \tl_if_empty:NF \acTerm {
    \acMeasure{\acLine\acTerm}
    \ifdim\wd\acBox>\acWidth
      \tl_if_empty:NF \acLine {
        \acSave \tl_put_right:Nn \acBody { \\ & \acIndent }
        \tl_put_left:Nn \acTerm {\acSign} \acMeasure{\acTerm} }
      \ifdim\wd\acBox>\acWidth \bool_set_true:N \acWide \fi
    \fi
    \tl_put_right:NV \acLine \acTerm \tl_clear:N \acTerm } }
\cs_new:Npn \acScan {
  \peek_remove_spaces:n {
    \peek_meaning_remove:NTF \q_stop {\acAdd \acSave}
      { \peek_catcode:NTF \c_group_begin_token {\acGroup} {\acToken} } } }
\cs_new:Npn \acGroup #1 { \tl_put_right:Nn \acTerm {{#1}} \acScan }
\cs_new:Npn \acToken #1 {
  \tl_if_in:nnT {([ \{} {#1} {\int_incr:N \acDepth}
  \tl_if_in:nnT {)] \}} {#1} {\int_decr:N \acDepth}
  \tl_if_in:nnT {+-} {#1} {\int_compare:nNnT {\acDepth}={0} {\acAdd}}
  \tl_put_right:Nn \acTerm {#1} \acScan }
\cs_new:Npn \acBuild #1#2 {
  \cs_set:Npn \acIndent {#1} \tl_clear:N \acBody \bool_set_false:N \acWide
  \seq_map_indexed_inline:Nn \acParts {
    \int_compare:nNnT {##1}>{1} {\tl_put_right:Nn \acBody {\\ #2}}
    \int_zero:N \acDepth \acScan ##2 \q_stop } }
\NewDocumentCommand{\autocong}{s O{} m}{
  \group_begin:
  \seq_set_split:Nnn \acParts {\equiv}{#3}
  \int_compare:nNnT {\seq_count:N\acParts}<{2}
    {\PackageError{autocong}{Missing~congruence~sign}{Use~\string\equiv~between~the~two~sides.}}
  \IfBooleanTF{#1}{\begin{equation*}}{\begin{equation}\tl_if_blank:nF{#2}{\label{#2}}}
  \hbox_set:Nn \acBox {\IfBooleanF{#1}{\normalfont(\theequation)}}
  \dim_set:Nn \acWidth {\displaywidth-\congreserve-\wd\acBox}
  \acMeasure{#3}
  \dim_compare:nNnTF {\wd\acBox}>{\acWidth}{
    \seq_pop_left:NN \acParts \acLHS
    \acMeasure{\acLHS\equiv{}} \dim_sub:Nn \acWidth {\wd\acBox}
    \acBuild{}{\equiv{} &}
    \bool_if:NTF \acWide {
      \acMeasure{\acLHS\equiv{}} \dim_add:Nn \acWidth {\wd\acBox-1.5em}
      \acBuild{\hspace{1.5em}}{& {}\equiv{}}
      \bool_if:NT \acWide {\PackageWarning{autocong}{Term~too~wide~for~display}}
      \begin{aligned}[b] &\acLHS\equiv{} \\ &\acIndent\acBody \end{aligned}
    }{ \begin{aligned}[b] \acLHS\equiv{} &\acBody \end{aligned} }
  }{#3}
  \IfBooleanTF{#1}{\end{equation*}}{\end{equation}}
  \group_end: \ignorespaces }
\ExplSyntaxOff

\usepackage{microtype,mlmodern}

\usepackage{hyperref}
\hypersetup{
    colorlinks=true,
    citecolor=green!80!black,
    linkcolor=blue,
    urlcolor=blue
}
\usepackage{orcidlink}

\theoremstyle{plain}

\numberwithin{equation}{section}

\newtheorem{theorem}{Theorem}[section]
\newtheorem{lemma}[theorem]{Lemma}
\newtheorem{corollary}[theorem]{Corollary}
\newtheorem{proposition}[theorem]{Proposition}
\newtheorem{conjecture}[theorem]{Conjecture}
\theoremstyle{definition}

\allowdisplaybreaks

\title[Congruences for restricted overpartitions]
{Congruences Modulo Powers of $2$ and $3$ for Certain Restricted Overpartitions}



\author[S. Maity]{Saikat Maity \orcidlink{0009-0004-7188-471X}}
\address[S. Maity]{Mathematical and Physical Sciences division, School of Arts and Sciences, Ahmedabad University, Navrangpura, Ahmedabad 380009, Gujarat, India}
\email{saikat.maity@ahduni.edu.in}

\author[M. P. Saikia]{Manjil P. Saikia \orcidlink{0000-0002-2997-6731}}
\address[M. P. Saikia]{Mathematical and Physical Sciences division, School of Arts \& Sciences, Ahmedabad University, Navrangpura, Ahmedabad 380009, Gujarat, India}
\email{manjil.saikia@ahduni.edu.in}

\author[P. Talukdar]{Prabal Talukdar \orcidlink{0009-0006-3713-1348}}
\address[P. Talukdar]{Mathematical and Physical Sciences Division, School of Arts \& Sciences, Ahmedabad University, Navrangpura, Ahmedabad 380009, Gujarat, India}
\email{prabaltalukdar89@gmail.com}

\thanks{Corresponding Author: Prabal Talukdar (prabaltalukdar89@gmail.com).}

\begin{document}

\begin{abstract}
Let $\overline{t}(n)$ denote the number of overpartitions of $n$ in which two successive parts may differ by an odd integer only if the larger part is overlined and the smallest part is overlined whenever it is odd. Using elementary generating function dissection techniques, we establish several infinite families of congruences for $\overline{t}(n)$ modulo $16$, $27$ and $128$, which extend known results in the literature. We also obtain explicit formulas for the residues of $\overline{t}(n)$ modulo $8$ and $24$ on certain arithmetic progressions.
\end{abstract}

\maketitle

\section{Introduction}\label{sec:intro}

For a positive integer $n$, a \emph{partition} of $n$ is an expression of $n$ as a sum of positive integers written in the form
\[
n=\lambda_1+\lambda_2+\cdots+\lambda_r,\qquad \lambda_1\geq\lambda_2\geq\cdots\geq\lambda_r\geq1,
\]
the summands $\lambda_i$ being called its \emph{parts}. We write $p(n)$ for the number of partitions of $n$, with $p(0)=1$ by convention (see \cite{An98}). For example, $p(4)=5$, the five partitions of $4$ being
\[
4,\qquad 3+1,\qquad 2+2,\qquad 2+1+1,\qquad 1+1+1+1.
\]
Throughout this paper, we adopt the customary $q$-series notation
\[
(a;q)_\infty:=\prod_{j=0}^{\infty}(1-aq^j),\qquad |q|<1,
\]
and, for brevity, write
\[
f_k:=(q^k;q^k)_\infty=\prod_{j=1}^{\infty}(1-q^{kj})\qquad (k\geq1).
\]
Euler's classical generating function for $p(n)$ takes the form (see \cite[p.~4, Theorem~1.1, Eq.~(1.2.3)]{An98})
\[
\sum_{n\geq0}p(n)q^n=\prod_{j\geq1}\frac{1}{1-q^j}=\frac{1}{f_1}.
\]

The value $p(4)=5$ encountered above is the first instance of one of the celebrated congruences discovered by Ramanujan while examining MacMahon's table of partition numbers. In particular, for all integers $n\geq0$, we have
\begin{align*}
p(5n+4)&\equiv0\pmod{5},\\
p(7n+5)&\equiv0\pmod{7},\\
p(11n+6)&\equiv0\pmod{11}.
\end{align*}
Ramanujan \cite{Ram19} proved the first two congruences in 1919, while his proof of the third appeared posthumously in \cite[Eq.~(4.7)]{Ram21}. These congruences have motivated the study of analogous arithmetic properties of numerous partition functions.

A natural generalization of the ordinary partition function arises by allowing the last occurrence of each distinct part in a partition to be overlined. Following Corteel and Lovejoy \cite{CL}, we call such a partition an \emph{overpartition} and denote by $\overline{p}(n)$ the number of overpartitions of $n$. For instance, the five partitions of $4$ listed above give rise to the following fourteen overpartitions,
\[
\begin{gathered}
4,\quad \overline{4},\quad 3+1,\quad \overline{3}+1,\quad 3+\overline{1},\quad \overline{3}+\overline{1},\quad 2+2,\quad 2+\overline{2},\\
2+1+1,\quad \overline{2}+1+1,\quad 2+1+\overline{1},\quad \overline{2}+1+\overline{1},\quad 1+1+1+1,\quad 1+1+1+\overline{1}.
\end{gathered}
\]
Thus, $\overline{p}(4)=14$. Separating the overlined parts from the non-overlined parts yields a partition into distinct parts and an ordinary partition, respectively. Consequently, the generating function for $\overline{p}(n)$ is given by
\[
\sum_{n\geq0}\overline{p}(n)q^n=\prod_{j\geq1}\frac{1+q^j}{1-q^j}=\frac{f_2}{f_1^2}.
\]
The arithmetic properties of $\overline{p}(n)$, particularly its congruences modulo powers of $2$ and $3$, have been investigated extensively, for instance, see the work of Mahlburg \cite{Mah}, Yao and Xia \cite{YX}, and Chen, Hou, Sun and Zhang \cite{CHSZ} to name just a few.

In 2015, Bringmann, Dousse, Lovejoy and Mahlburg \cite{BDLM} introduced a family of overpartitions known as \emph{overpartitions with restricted odd differences}. In such an overpartition, two successive parts may differ by an odd integer only if the larger part is overlined, and the smallest part must be overlined whenever it is odd. We denote by $\overline{t}(n)$ the number of such overpartitions of $n$. For instance, $\overline{t}(4)=8$, the admissible overpartitions being
\[
4,\quad \overline{4},\quad 3+\overline{1},\quad \overline{3}+\overline{1},\quad 2+2,\quad 2+\overline{2},\quad \overline{2}+1+\overline{1},\quad 1+1+1+\overline{1}.
\]

These restrictions also admit a natural generalization. For each integer $k\geq1$, let $\overline{t}^{(k)}(n)$ denote the number of overpartitions of $n$ in which every non-overlined part is congruent modulo $k$ to the part immediately following it, with the convention that the smallest part is followed by $0$. The combinatorial argument of Bringmann et al.~\cite[p.~7]{BDLM} yields
\begin{equation}\label{eq:gf}
\sum_{n\geq0}\overline{t}^{(k)}(n)q^n=\frac{f_{k+1}}{f_1f_k}.
\end{equation}
The specializations $k=1$ and $k=2$ recover $\overline{p}(n)$ and $\overline{t}(n)$, respectively. In particular, setting $k=2$ in \eqref{eq:gf}, we obtain the generating function \cite[Corollary~2, Eq.~(5)]{BDLM}
\begin{equation}\label{eq:gft}
\sum_{n\geq0}\overline{t}(n)q^n=\frac{f_3}{f_1f_2}.
\end{equation}

Bringmann et al.~\cite[Corollary~3(2)]{BDLM} showed that $\overline{t}(n)$ is divisible by $3$ unless $n$ is a perfect square. In particular, $\overline{t}(3n+2)\equiv0\pmod{3}$, a congruence which Hanson and Smith~\cite{HS} subsequently showed to be the only one of the form $\overline{t}(\ell n+a)\equiv0\pmod{\ell}$, where $\ell$ is prime and $0\leq a<\ell$. A richer arithmetic structure emerges when one considers more general arithmetic progressions. Early contributions in this direction were made by Mahadeva Naika and Gireesh~\cite{NG}, Chern and Hao~\cite{CH}, and Hirschhorn and Sellers~\cite{HiSe}. Lin et al.~\cite{LLWX} established two infinite families of congruences modulo $5$ and $27$, respectively. Two further congruences modulo $5$, obtained by Hanson and Smith~\cite{HS} using the theory of modular forms, were subsequently given elementary proofs by Paudel, Sellers and Wang~\cite{PSW}. Related investigations may be found in \cite{GJ,GMJ}. 

The arithmetic of $\overline{t}^{(k)}(n)$ for other values of $k$ has also been studied in \cite{NG,SJ,Xu,ZZ}, while an analogous investigation for overpartition pairs was undertaken by Mahadeva Naika and Harishkumar~\cite{NH}. Of particular relevance to the present work are the infinite families of congruences for $\overline{t}(n)$ established by Zhang, first modulo $81$~\cite{Zh81} and subsequently modulo $16$, $32$ and $64$~\cite{Zh}. Motivated by these results, we investigate the arithmetic of $\overline{t}(n)$ modulo higher powers of $2$ and $3$. 

We begin with the following infinite family of congruences modulo $128$.

\begin{theorem}\label{thm:1}
For all integers $\alpha,n\geq0$,
\[
\overline{t}\bigl(4^\alpha(72n+69)\bigr)\equiv0\pmod{128}.
\]
\end{theorem}

\noindent Theorem~\ref{thm:1} improves the modulus in Zhang's congruence~\cite[Theorem~1.1]{Zh} from $64$ to $128$. Since $4^\alpha(72n+69)$ is never a perfect square, the result of Bringmann et al.~\cite[Corollary~3(2)]{BDLM} allows us to improve the modulus further to $384$ (see Corollary~\ref{cor:thm1-mod384}).

\begin{theorem}\label{thm:2}
For all integers $\alpha,n\geq0$,
\[
\overline{t}\bigl(9^\alpha(96n+36)\bigr)\equiv0\pmod{16}.
\]
\end{theorem}

\noindent For $\alpha=0$, Theorem~\ref{thm:2} improves the congruence $\overline{t}(96n+36)\equiv0\pmod{8}$ of Chern and Hao \cite{CH} to the modulus $16$. Moreover, Zhang \cite[(7.9)--(7.10)]{Zh} already showed (take $n=8N+3$ in \cite[(7.10)]{Zh}) that
\[
\overline{t}\bigl(9^{\alpha}(96N+36)\bigr)\equiv\overline{t}(96N+36)\pmod{16}\qquad(\alpha,N\geq0),
\]
so that the whole family reduces to its base case $\alpha=0$. The new ingredient in Theorem~\ref{thm:2} is thus the vanishing of $\overline{t}(96n+36)$ modulo $16$, from which the entire family follows. For $n\equiv1\pmod3$, this vanishing is also a consequence of Zhang's congruence $\overline{t}(72n+60)\equiv0\pmod{16}$ \cite[Theorem~1.8]{Zh}, since $96(3k+1)+36=72(4k+1)+60$; the cases $n\equiv0,2\pmod3$ are new.

Our next result extends a congruence of Lin, Liu, Wang and Xiao~\cite[Theorem~1.2]{LLWX} by allowing an additional factor of $4^{2\alpha}$ in the argument of $\overline{t}$.

\begin{theorem}\label{thm:3}
For all integers $\alpha,\beta,n\geq0$,
\[
\overline{t}\bigl(4^{2\alpha}9^{\beta}(72n+69)\bigr)\equiv0\pmod{27}.
\]
\end{theorem}

In addition to the congruences established above, we obtain explicit formulas for the residues of $\overline{t}(n)$ modulo~$8$ on certain arithmetic progressions. Our motivation comes from the recent work of Zhang and Zhang \cite[Theorems~1.3--1.9]{ZZ}, who obtained analogous results for $\overline{t}^{(3)}(n)$ modulo~$8$ and~$16$. In particular, they characterized the non-vanishing residues in terms of perfect-square conditions and derived several infinite families of congruences therefrom.

In this connection, Hirschhorn and Sellers \cite[Theorem~1.4, Eq.~(7)]{HiSe} proved that, for all integers $n\geq0$,
\[
\overline{t}(48n+24)\equiv0\pmod{12}.
\]
In Theorems~\ref{thm:4} and~\ref{thm:5} below, we establish the corresponding residue formulas for $\overline{t}(n)$ modulo~$8$ and derive several infinite families of congruences as consequences. Furthermore, by employing a result of Bringmann, Dousse, Lovejoy and Mahlburg \cite[Corollary~3(2)]{BDLM}, we obtain the corresponding residue formulas modulo~$24$, which, in particular, yield a refinement of the above congruence of Hirschhorn and Sellers (see Proposition~\ref{prop:mod24} and Corollary~\ref{cor:mod24}).

Throughout this paper, for an odd prime $p$, we denote by $\left(\frac{\cdot}{p}\right)$ the Legendre symbol. In particular, $\left(\frac{a}{p}\right)=-1$ if and only if $a$ is a quadratic nonresidue modulo $p$. 

\begin{theorem}\label{thm:4}
Let $\alpha,\beta,n$ be nonnegative integers, and let $m$ be a positive integer satisfying $\gcd(m,6)=1$. Then
\[
\overline{t}\bigl(4^\alpha9^\beta m^2(48n+24)\bigr)\equiv
\begin{cases}
4,&\text{if }n=6r^2+6r+1\text{ for some }r\geq0,\\
0,&\text{otherwise}
\end{cases}
\pmod{8}.
\]
Moreover, let $p\geq5$ be a prime. For every integer $j$ satisfying $1\leq j\leq p-1$, we have
\[
\overline{t}\bigl(4^\alpha9^\beta m^2(48p^2n+48pj+24p^2)\bigr)\equiv0\pmod{8}.
\]
For every such $j$ satisfying
\[
\left(\frac{6j+3}{p}\right)=-1,
\]
we also have
\[
\overline{t}\bigl(4^\alpha9^\beta m^2(48pn+48j+24)\bigr)\equiv0\pmod{8}.
\]
\end{theorem}

\begin{theorem}\label{thm:5}
Let $n$ be a nonnegative integer, and let $m$ be a positive odd integer. Then
\[
\overline{t}\bigl(m^2(48n+6)\bigr)\equiv
\begin{cases}
2(-1)^{ r+ \frac{m^2-1}{8}},&\text{if }n=2r^2-r\text{ for some }r\in\mathbb Z,\\
0,&\text{otherwise}
\end{cases}
\pmod{8}.
\]
Moreover, let $p\geq3$ be a prime. For every integer $j$ satisfying $1\leq j\leq p-1$, we have
\[
\overline{t}\bigl(m^2(48p^2n+48pj+6p^2)\bigr)\equiv0\pmod{8}.
\]
For every such $j$ satisfying
\[
\left(\frac{8j+1}{p}\right)=-1,
\]
we also have
\[
\overline{t}\bigl(m^2(48pn+48j+6)\bigr)\equiv0\pmod{8}.
\]
\end{theorem}

The remainder of the paper is organized as follows. In Section~\ref{sec:prelim}, we recall the theta-function identities and dissection formulas used in our proofs. In Section~\ref{sec:proof_thm:1}, we prove Theorem~\ref{thm:1} and deduce Corollary~\ref{cor:thm1-mod384}, which improves the modulus from $128$ to $384$. Sections~\ref{sec:proof_thm:2} and~\ref{sec:proof_thm:3} contain the proofs of Theorems~\ref{thm:2} and~\ref{thm:3}, respectively. We then prove Theorems~\ref{thm:4} and~\ref{thm:5} in Sections~\ref{sec:proof_thm:4} and~\ref{sec:proof_thm:5} and derive their refinements modulo~$24$ at the end of Section~\ref{sec:proof_thm:5}. We conclude the paper with some remarks and conjectures in Section~\ref{sec:conc}.

\subsection*{AI Disclosure}

We now disclose how each author used AI tools while preparing this paper.
\begin{itemize}
    \item The first author used the open-source model Kimi K3.1 Pro and Anthropic's Claude Sonnet~5.5 to transcribe his handwritten proofs of some of the results presented here into \LaTeX{} and to improve their exposition, and also to carry out numerical checks, to prepare the references, and to check the consistency of the notation and cross-references.
    
    \item The second author directed this project, after he found numerically the congruences in Theorems \ref{thm:1}, \ref{thm:2} and \ref{thm:3}. Using Anthropic's Claude Fable 5.1 he further experimented and found some more conjectures which we list in Section \ref{sec:conc}. He then used Claude Opus 5.5 for some exploratory discussions to hone down on possible proof strategies. Some of the strategies involved the theory of modular forms, which we ignored completely for this project, whereas some we used here but nothing completely in the form that Opus 5.5 suggested. After a draft of the paper was written, he used the open source model Kimi K3.1 Pro to do an extensive literature survey and proof audit. The final version of this paper was then reviewed using Opus 5.5 for any errors, etc.
    
    \item The third author used OpenAI's GPT-6.2 Astra to carry out numerical experiments which led him to formulate, as conjectures, the results subsequently proved in Theorems~\ref{thm:4} and~\ref{thm:5}. He then used GPT-6.2 Astra and Opus 5.5 to transcribe some of the results presented here  into \LaTeX{} and to improve their exposition. Finally, he used OpenAI's GPT-6.3 Astra and Anthropic's Claude Fable 5.2 to revise Section~\ref{sec:intro}, check the consistency of the notation and identify possible errors throughout the paper.
    
\end{itemize}
All three authors take complete responsibility of the contents of this paper. They also acknowledge the support of SAIR Open Math Model which generously provided the compute for Kimi K3.1 Pro.

\section{Preliminaries}\label{sec:prelim}


Ramanujan's general theta function is defined by
\begin{equation}\label{eq:general-theta}
f(a,b):=\sum_{n\in\mathbb{Z}}a^{\frac{n(n+1)}{2}}b^{\frac{n(n-1)}{2}},\qquad |ab|<1.
\end{equation}
By the Jacobi triple product identity \cite[p.~10, Theorem~1.3.3, Eq.~(1.3.11)]{Ber}, we have
\[
f(a,b)=(-a;ab)_\infty(-b;ab)_\infty(ab;ab)_\infty.
\]
A classical specialization of \eqref{eq:general-theta} is 
\begin{equation}\label{eq:psi}
\psi(q):=f(q,q^3)=\sum_{n\geq0}q^{\frac{n(n+1)}{2}}
=\sum_{n\in\mathbb{Z}}q^{2n^2-n}
=\frac{f_2^2}{f_1}.
\end{equation}
The series definition of $\psi(q)$ is given in \cite[p.~6, Eq.~(1.2.3)]{Ber}, and its product representation follows from \cite[pp.~11--12, Corollary~1.3.4, Eq.~(1.3.14)]{Ber}.

Replacing $q$ by $-q$ in \eqref{eq:psi} gives
\begin{equation}\label{eq:psi-minus}
\psi(-q)=\sum_{n\in\mathbb{Z}}(-1)^nq^{2n^2-n}
=\frac{f_1f_4}{f_2}.
\end{equation}
We also need Jacobi's identity
\begin{equation}\label{eq:jacobi-identity}
f_1^3=\sum_{n\geq0}(-1)^n(2n+1)q^{\frac{n(n+1)}{2}},
\end{equation}
which is \cite[p.~14, Theorem~1.3.9, Eq.~(1.3.24)]{Ber}.

\begin{lemma}[{\cite[Lemma~2.1]{Zh}, \cite[Lemma~6]{Zh81}}]\label{lem:product-congruence}
Let $p$ be prime and let $k,r$ be positive integers. Then
\autocong*{f_k^{p^r}\equiv f_{pk}^{p^{r-1}}\pmod{p^r}.}
In particular,
\autocong[eq:product-congruence-2]{f_k^{2^r}\equiv f_{2k}^{2^{r-1}}\pmod{2^r},}
and
\autocong[eq:product-congruence-3]{f_k^{3^r}\equiv f_{3k}^{3^{r-1}}\pmod{3^r}.}
\end{lemma}

The following $2$-dissections are classical. The identities \eqref{eq:d:f1sq} and \eqref{eq:d:f14} are due to Ramanujan, see \cite[p.~40, Entry~25(i),(ii) and (v),(vi)]{BerIII}, respectively; \eqref{eq:d:f33f1} and \eqref{eq:d:f13f3} are due to Hirschhorn, Garvan and Borwein \cite{HGB}; \eqref{eq:d:f1isq} is \cite[Theorem~1]{HS05}; \eqref{eq:d:f3f13} appears in \cite{XY13}; \eqref{eq:d:f1f3ratio} and \eqref{eq:d:f3f1} are \cite[Eqs.~(2.17) and (2.18)]{YX}; and \eqref{eq:d:f1i4}, \eqref{eq:d:f1f3} and \eqref{eq:d:if1f3} are \cite[Eqs.~(1.10.1), (30.12.1) and (30.12.3)]{Hir}, respectively.

\begin{lemma}\label{lem:d2}
\begin{align}
f_{1}^{2}&=\frac{f_{2} f_{8}^{5}}{f_{4}^{2} f_{16}^{2}} -  2 q \frac{f_{2} f_{16}^{2}}{f_{8}}\label{eq:d:f1sq}\\[3pt]
\frac{1}{f_{1}^{2}}&=\frac{f_{8}^{5}}{f_{2}^{5} f_{16}^{2}} +  2 q \frac{f_{4}^{2} f_{16}^{2}}{f_{2}^{5} f_{8}}\label{eq:d:f1isq}\\[3pt]
f_{1}^{4}&=\frac{f_{4}^{10}}{f_{2}^{2} f_{8}^{4}} -  4 q \frac{f_{2}^{2} f_{8}^{4}}{f_{4}^{2}}\label{eq:d:f14}\\[3pt]
\frac{1}{f_{1}^{4}}&=\frac{f_{4}^{14}}{f_{2}^{14} f_{8}^{4}} +  4 q \frac{f_{4}^{2} f_{8}^{4}}{f_{2}^{10}}\label{eq:d:f1i4}\\[3pt]
\frac{f_{3}^{3}}{f_{1}}&=\frac{f_{4}^{3} f_{6}^{2}}{f_{2}^{2} f_{12}} +  q \frac{f_{12}^{3}}{f_{4}}\label{eq:d:f33f1}\\[3pt]
\frac{f_{1}^{3}}{f_{3}}&=\frac{f_{4}^{3}}{f_{12}} -  3 q \frac{f_{2}^{2} f_{12}^{3}}{f_{4} f_{6}^{2}}\label{eq:d:f13f3}\\[3pt]
\frac{f_{3}}{f_{1}^{3}}&=\frac{f_{4}^{6} f_{6}^{3}}{f_{2}^{9} f_{12}^{2}} +  3 q \frac{f_{4}^{2} f_{6} f_{12}^{2}}{f_{2}^{7}}\label{eq:d:f3f13}\\[3pt]
\frac{f_1}{f_3}&=\frac{f_2f_{16}f_{24}^2}{f_6^2f_8f_{48}}-q\frac{f_2f_8^2f_{12}f_{48}}{f_4f_6^2f_{16}f_{24}}\label{eq:d:f1f3ratio}\\[3pt]
\frac{f_{3}}{f_{1}}&=\frac{f_{4} f_{6} f_{16} f_{24}^{2}}{f_{2}^{2} f_{8} f_{12} f_{48}} +  q \frac{f_{6} f_{8}^{2} f_{48}}{f_{2}^{2} f_{16} f_{24}}\label{eq:d:f3f1}\\[3pt]
f_{1} f_{3}&=\frac{f_{2} f_{8}^{2} f_{12}^{4}}{f_{4}^{2} f_{6} f_{24}^{2}} -  q \frac{f_{4}^{4} f_{6} f_{24}^{2}}{f_{2} f_{8}^{2} f_{12}^{2}}\label{eq:d:f1f3}\\[3pt]
\frac{1}{f_{1} f_{3}}&=\frac{f_{8}^{2} f_{12}^{5}}{f_{2}^{2} f_{4} f_{6}^{4} f_{24}^{2}} +  q \frac{f_{4}^{5} f_{24}^{2}}{f_{2}^{4} f_{6}^{2} f_{8}^{2} f_{12}}\label{eq:d:if1f3}
\end{align}
\end{lemma}

The following $3$-dissections are classical as well. The identities \eqref{eq:d:t1} and \eqref{eq:d:t2} are due to Ramanujan, see \cite[p.~49, Corollary~(i) and (ii)]{BerIII}, respectively; \eqref{eq:d:t3} is \cite[Theorem~1, Eq.~(2)]{HS05}; and \eqref{eq:d:t4} is \cite[Lemma~2.2]{HS10}.

\begin{lemma}\label{lem:d3}
\begin{align}
\frac{f_{1}^{2}}{f_{2}}&=\frac{f_{9}^{2}}{f_{18}} -  2 q \frac{f_{3} f_{18}^{2}}{f_{6} f_{9}}\label{eq:d:t1}\\[3pt]
\frac{f_{2}^{2}}{f_{1}}&=\frac{f_{6} f_{9}^{2}}{f_{3} f_{18}} +  q \frac{f_{18}^{2}}{f_{9}}\label{eq:d:t2}\\[3pt]
\frac{f_{2}}{f_{1}^{2}}&=\frac{f_{6}^{4} f_{9}^{6}}{f_{3}^{8} f_{18}^{3}} +  2 q \frac{f_{6}^{3} f_{9}^{3}}{f_{3}^{7}} +  4 q^{2} \frac{f_{6}^{2} f_{18}^{3}}{f_{3}^{6}}\label{eq:d:t3}\\[3pt]
\frac{f_{1}}{f_{2}^{2}}&=\frac{f_{3}^{2} f_{9}^{3}}{f_{6}^{6}} -  q \frac{f_{3}^{3} f_{18}^{3}}{f_{6}^{7}} +  q^{2} \frac{f_{3}^{4} f_{18}^{6}}{f_{6}^{8} f_{9}^{3}}\label{eq:d:t4}
\end{align}
\end{lemma}

\begin{lemma}\label{lem:mod2}
Let
\begin{align*}
\Phi_0&=f_1f_4f_6f_{12}+\frac{f_{12}f_{16}}{f_2f_3}+q\frac{f_2f_3f_{48}}{f_6},\\
\Phi_1&=\frac{f_4^2f_{12}^2}{f_1f_2f_6}+\frac{f_1f_4f_{24}}{f_6},\\
\Phi_2&=f_1f_4f_6f_{12}+\frac{f_3f_6f_{16}}{f_2}+q\frac{f_2f_3f_{48}}{f_6}.
\end{align*}
Then $\Phi_0\equiv\Phi_1\equiv\Phi_2\equiv0\pmod2$.
\end{lemma}

\begin{proof}
All congruences in this proof are modulo $2$.

By \eqref{eq:product-congruence-2}, $f_k^2\equiv f_{2k}$   and hence \eqref{eq:d:f1f3} gives
\autocong*{f_1f_3\equiv \frac{f_2f_{16}}{f_6f_8}+q\frac{f_6f_{48}}{f_2f_{24}}.}
Multiplication by $f_4f_6f_{12}/f_3$ now yields
\autocong*{
  f_1f_4f_6f_{12}
  \equiv\frac{f_2f_4f_{12}f_{16}}{f_3f_8}
  +q\frac{f_4f_6^2f_{12}f_{48}}{f_2f_3f_{24}}
  \equiv\frac{f_{12}f_{16}}{f_2f_3}+q\frac{f_2f_{48}}{f_3}
  \equiv\frac{f_{12}f_{16}}{f_2f_3}+q\frac{f_2f_3f_{48}}{f_6},
}
where $f_4\equiv f_2^2$, $f_8\equiv f_2^4$, $f_6^2f_{12}\equiv f_{12}^2\equiv f_{24}$, and $f_6\equiv f_3^2$. Hence $\Phi_0\equiv0$. 

Moreover, $f_3^2f_6\equiv f_{12}$ gives
\autocong*{\frac{f_3f_6f_{16}}{f_2}\equiv\frac{f_{12}f_{16}}{f_2f_3},}
so $\Phi_2\equiv\Phi_0\equiv0$. 

Finally, write $P=f_4^2f_{12}^2/(f_1f_2f_6)$ and $Q=f_1f_4f_{24}/f_6$. Then
\autocong*{\frac QP=\frac{f_1^2f_2f_{24}}{f_4f_{12}^2} \equiv\frac{f_2^2f_{24}}{f_4f_{24}}\equiv1,}
and therefore $\Phi_1=P+Q\equiv2P\equiv0$.
\end{proof}

\section{Proof of Theorem~\ref{thm:1}}\label{sec:proof_thm:1}

 We first prove Theorem~\ref{thm:1} for $\alpha=0,1,2$ (Propositions~\ref{prop:a0}, \ref{prop:a1} and \ref{prop:a2}), and then prove the general result of Theorem~\ref{thm:1}. 
 
\begin{lemma}\label{lem:start}
\begin{align}
\sum_{n\ge0}\overline{t}(4n+1)q^n&=\frac{f_2^8f_3^3f_{12}}{f_1^9f_4f_6^3},\label{eq:G1}\\
\sum_{n\ge0}\overline{t}(4n)q^n&=\frac{f_2^5f_3^2f_4}{f_1^8f_{12}}.\label{eq:G0}
\end{align}
\end{lemma}

\begin{proof}
\eqref{eq:G1} is \cite[Eq. (3.2)]{Zh}, while \eqref{eq:G0} is \cite[Eq. (3.9)]{Zh}.
\end{proof}

\begin{proposition}\label{prop:a0}
For all $n\ge0$, $\overline{t}(72n+69)\equiv0\pmod{128}$.
\end{proposition}

\begin{proof}
Write \eqref{eq:G1} as
\[
\sum_{n\ge0}\overline{t}(4n+1)q^n=\frac{f_3^3f_{12}}{f_6^3}\cdot\frac{f_2^2}{f_1}\left(\frac{f_2}{f_1^2}\right)^4\frac{f_2^2}{f_4}.
\]
Substituting \eqref{eq:d:t2}, \eqref{eq:d:t3} and, with $q$ replaced by $q^2$, \eqref{eq:d:t1}, extracting the terms $q^{3n+2}$, dividing by $q^2$ and replacing $q^3$ by $q$, we obtain
\autocong[eq:HZ]{
  \sum_{n\ge0}\overline{t}(12n+9)q^n
  \equiv -2 \frac{f_{2}^{15} f_{3}^{26} f_{12}^{2}}{f_{1}^{30} f_{6}^{14}}
  + 48 \frac{f_{1}^{4} f_{3}^{4} f_{4} f_{6}^{3}}{f_{2}^{4} f_{12}}
  + 48 q \frac{f_{3} f_{6}^{3} f_{12}^{2}}{f_{1}^{3}}
  + 48 q \frac{f_{3}^{3} f_{4} f_{12}^{3}}{f_{1} f_{2}^{3}} \pmod{128}.
}
Applying \eqref{eq:d:t1}--\eqref{eq:d:t4} to each term of \eqref{eq:HZ} and extracting the terms $q^{3n+2}$, we obtain
\autocong[eq:HB]{
  \sum_{n\ge0}\overline{t}(36n+33)q^n
  \equiv 48 \frac{f_{4}^{3} f_{6}^{2} f_{12}}{f_{1}^{2} f_{2}^{3} f_{3}^{2}}
  + 16 \frac{f_{1}^{4} f_{3}^{4} f_{4}^{2} f_{6}}{f_{2}^{4}}
  - 32 \frac{f_{4}^{2} f_{12}^{2}}{f_{2}^{2} f_{6}}
  + 32 q \frac{f_{2} f_{24}^{2}}{f_{1} f_{3}}
  + 64 q f_{1} f_{3} f_{6} f_{12} f_{24} \pmod{128}.
}
Applying Lemma~\ref{lem:d2} to each term of \eqref{eq:HB} and extracting the terms $q^{2n+1}$, we obtain
\autocong[eq:PZ]{\sum_{n\ge0}\overline{t}(72n+69)q^n\equiv 64 f_{1} f_{4} f_{6} f_{12} + 64 \frac{f_{12} f_{16}}{f_{2} f_{3}} + 64 q \frac{f_{2} f_{3} f_{48}}{f_{6}} \pmod{128}.}

By Lemma~\ref{lem:mod2}, the right-hand side of \eqref{eq:PZ} is $64 \Phi_0\equiv0\pmod{128}$, which proves the proposition.

\end{proof}

\begin{lemma}\label{lem:K}
We have
\autocong[eq:HAB]{
  \sum_{n\ge0}\overline{t}(12n)q^n
  \equiv \frac{f_{2}^{15} f_{3}^{24}}{f_{1}^{30} f_{6}^{8} f_{12}^{2}}
  - 8 q \frac{f_{2}^{15} f_{3}^{21} f_{12}}{f_{1}^{29} f_{4} f_{6}^{8}}
  + 48 q^{2} \frac{f_{2}^{15} f_{3}^{18} f_{12}^{4}}{f_{1}^{28} f_{4}^{2} f_{6}^{8}}
  - 48 q^{2} \frac{f_{2}^{12} f_{3}^{12} f_{6} f_{12}}{f_{1}^{26} f_{4}} \pmod{128},
}
and
\autocong[eq:K]{
  \sum_{n\ge0}\overline{t}(36n+24)q^n
  \equiv 16 \frac{f_{1}^{2} f_{2}^{2} f_{3}^{4} f_{6}}{f_{4}^{2}}
  - 48 \frac{f_{1}^{4} f_{6}^{2} f_{12}}{f_{2} f_{3}^{2} f_{4}}
  + 24 \frac{f_{4} f_{6}^{8}}{f_{2}^{3} f_{3}^{6} f_{12}}
  + 48 q \frac{f_{1} f_{6}^{4} f_{12}^{2}}{f_{2}^{3} f_{3}}
  + 32 q \frac{f_{1} f_{2} f_{24}^{2}}{f_{3} f_{4}^{2}}
  + 32 q^{2} \frac{f_{3}^{2} f_{12}^{2} f_{24}^{2}}{f_{4}^{2} f_{6}}
  + 64 q^{2} \frac{f_{24} f_{48}}{f_{8}} \pmod{128}.
}
\end{lemma} 

\begin{proof}
Write \eqref{eq:G0} as
\[
\sum_{n\ge0}\overline{t}(4n)q^n=\frac{f_3^2}{f_{12}}\left(\frac{f_2}{f_1^2}\right)^4\frac{f_2^2}{f_4}\cdot\frac{f_4^2}{f_2}.
\]
Substituting \eqref{eq:d:t3} and, with $q$ replaced by $q^2$, \eqref{eq:d:t1} and \eqref{eq:d:t2}, extracting the terms $q^{3n}$ and replacing $q^3$ by $q$, we obtain \eqref{eq:HAB}. Applying \eqref{eq:d:t1}--\eqref{eq:d:t4} to each term of \eqref{eq:HAB} and extracting the terms $q^{3n+2}$ gives \eqref{eq:K}.
\end{proof}

\begin{proposition}\label{prop:a1}
For all $n\ge0$, $\overline{t}(4(72n+69))\equiv0\pmod{128}$.
\end{proposition}

\begin{proof}
Applying Lemma~\ref{lem:d2} to each term of \eqref{eq:K} and extracting the terms $q^{2n+1}$, we obtain
\autocong[eq:PA]{
  \sum_{n\ge0}\overline{t}(72n+60)q^n
  \equiv 48 \frac{f_{8}^{2} f_{12}^{2}}{f_{1}^{4} f_{2}^{3} f_{4} f_{6}}
  - 32 \frac{f_{6}^{2} f_{8}^{2}}{f_{1} f_{3} f_{4}}
  + 64 \frac{f_{1} f_{2} f_{3} f_{8} f_{12}}{f_{6}}
  + 32 \frac{f_{4} f_{12}^{2}}{f_{2} f_{6}}
  + 48 q \frac{f_{2} f_{6}^{3} f_{24}^{2}}{f_{1}^{3} f_{3}^{3} f_{12}}
  + 64 q \frac{f_{1} f_{2} f_{3} f_{4} f_{48}}{f_{6} f_{8}}
  + 32 q f_{1}^{2} f_{2} f_{3}^{2} f_{4} f_{6} f_{12}^{2}
  + 64 q f_{8} f_{12} f_{24}
  + 64 q^{2} \frac{f_{24} f_{48}}{f_{4}} \pmod{128}.
}
Applying Lemma~\ref{lem:d2} to \eqref{eq:PA} and extracting the terms $q^{2n+1}$, we obtain
\autocong[eq:PB]{
  \sum_{n\ge0}\overline{t}(144n+132)q^n
  \equiv 32 \frac{f_{6}^{2} f_{8}^{2}}{f_{1} f_{2} f_{3}}
  + 64 \frac{f_{1} f_{4} f_{8} f_{12}}{f_{3}}
  + 48 \frac{f_{1}^{3} f_{2} f_{4}^{2} f_{6}^{2}}{f_{3}}
  - 32 \frac{f_{2}^{2} f_{12}^{2}}{f_{6}}
  + 64 \frac{f_{4} f_{24}}{f_{6}}
  + 64 \frac{f_{4} f_{6} f_{24}}{f_{12}}
  + 64 f_{4} f_{6} f_{12}
  + 16 q \frac{f_{3}^{3} f_{4}^{2} f_{12}^{4}}{f_{1} f_{2}^{3} f_{6}^{2}}
  + 32 q \frac{f_{2} f_{24}^{2}}{f_{1} f_{3}} \pmod{128}.
}
Applying Lemma~\ref{lem:d2} to \eqref{eq:PB} and extracting the terms $q^{2n+1}$, we obtain
\autocong[eq:PC]{\sum_{n\ge0}\overline{t}(4(72n+69))q^n\equiv 64 \frac{f_{4}^{2} f_{12}^{2}}{f_{1} f_{2} f_{6}} + 64 \frac{f_{1} f_{4} f_{24}}{f_{6}} \pmod{128}.}

By Lemma~\ref{lem:mod2}, the right-hand side of \eqref{eq:PC} is $64 \Phi_1\equiv0\pmod{128}$. Hence the proposition follows.

\end{proof}

\begin{proposition}\label{prop:a2}
For all $n\ge0$, $\overline{t}(4^2 (72n+69))\equiv0\pmod{128}$.
\end{proposition}

\begin{proof}
Applying Lemma~\ref{lem:d2} to \eqref{eq:K} and extracting the terms $q^{2n}$, we obtain
\autocong[eq:Ke]{
  \sum_{n\ge0}\overline{t}(72n+24)q^n
  \equiv -48 \frac{f_{2} f_{6} f_{24}^{2}}{f_{1}^{3} f_{3}^{3} f_{12}^{3}}
  + 24 \frac{f_{2} f_{3}^{5} f_{6}^{5} f_{12}}{f_{1}^{3} f_{24}^{2}}
  + 16 \frac{f_{1}^{3} f_{6}^{2} f_{8}^{2}}{f_{2}^{4} f_{3} f_{4}^{3}}
  + 32 q \frac{f_{2} f_{24}^{2}}{f_{1}^{2} f_{3}^{2} f_{4} f_{6}}
  + 48 q \frac{f_{1}^{2} f_{3}^{2} f_{4}^{3} f_{6} f_{12}^{2}}{f_{2} f_{8}^{2}}
  + 32 q \frac{f_{24}^{2}}{f_{2}^{2} f_{12}}
  + 32 q \frac{f_{2} f_{8}^{2} f_{12}^{2}}{f_{4} f_{6}}
  + 64 q \frac{f_{2} f_{6} f_{12} f_{16}}{f_{4}}
  + 64 q \frac{f_{12} f_{24}}{f_{4}}
  + 64 q^{3} \frac{f_{1} f_{3} f_{12} f_{24} f_{48}}{f_{2} f_{6}} \pmod{128}.
}
Applying Lemma~\ref{lem:d2} to \eqref{eq:Ke} and extracting the terms $q^{2n+1}$, we obtain
\autocong[eq:M]{
  \sum_{n\ge0}\overline{t}(144n+96)q^n
  \equiv -56 \frac{f_{2}^{2} f_{3}^{4} f_{12}^{2}}{f_{1}^{6} f_{6}^{3}}
  - 48 \frac{f_{4}^{2} f_{6}^{3}}{f_{1}^{2} f_{2}^{4}}
  + 32 \frac{f_{12}^{2}}{f_{1}^{2} f_{6}}
  - 32 \frac{f_{1} f_{4}^{2} f_{6}^{2}}{f_{2} f_{3}}
  + 64 \frac{f_{1} f_{3} f_{6} f_{8}}{f_{2}}
  + 64 \frac{f_{6} f_{12}}{f_{2}}
  + 32 q \frac{f_{1} f_{2} f_{24}^{2}}{f_{3} f_{4}^{2}}
  + 32 q f_{2}^{2} f_{3}^{2} f_{6} f_{12}^{2}
  + 64 q f_{4} f_{12} f_{24} \pmod{128}.
}
Applying Lemma~\ref{lem:d2} to \eqref{eq:M} and extracting the terms $q^{2n+1}$, we obtain
\autocong[eq:QA]{
  \sum_{n\ge0}\overline{t}(288n+240)q^n
  \equiv 32 \frac{f_{6}^{2} f_{8}^{2}}{f_{1} f_{3} f_{4}}
  + 64 \frac{f_{1} f_{12} f_{16}}{f_{2} f_{3} f_{4}}
  + 48 \frac{f_{1}^{2} f_{3}^{2} f_{24}^{2}}{f_{12}^{3}}
  + 32 f_{1}^{2} f_{3}^{2} f_{12}
  + 64 \frac{f_{2} f_{24}}{f_{6}}
  + 64 f_{2} f_{6} f_{12}
  + 64 f_{4} f_{16}
  - 16 q \frac{f_{2}^{4} f_{3}^{4} f_{24}^{2}}{f_{6}^{2} f_{12}}
  + 64 q f_{8} f_{12} f_{24}
  - 16 q^{2} \frac{f_{1}^{4} f_{12}^{3} f_{24}^{2}}{f_{2}^{4} f_{6}^{2}} \pmod{128}.
}
Applying Lemma~\ref{lem:d2} to \eqref{eq:QA} and extracting the terms $q^{2n+1}$, we obtain
\autocong[eq:QB]{
  \sum_{n\ge0}\overline{t}(576n+528)q^n
  \equiv -16 \frac{f_{1}^{4} f_{6} f_{12}^{2}}{f_{3}^{4}}
  + 64 \frac{f_{2}^{2} f_{12}^{2}}{f_{6}}
  + 64 \frac{f_{4} f_{24}}{f_{6}}
  + 64 q f_{2} f_{8} f_{12} f_{24} \pmod{128}.
}
Applying Lemma~\ref{lem:d2} to \eqref{eq:QB} and extracting the terms $q^{2n+1}$, we obtain
\autocong[eq:QC]{
  \sum_{n\geq0}\overline{t}(4^2 (72n+69))q^n
  \equiv 64 f_{1} f_{4} f_{6} f_{12}
  + 64 \frac{f_{3} f_{6} f_{16}}{f_{2}}
  + 64 q \frac{f_{2} f_{3} f_{48}}{f_{6}} \pmod{128}.
}

Consequently, the right-hand side of \eqref{eq:QC} is $64\Phi_2\equiv0\pmod{128}$ by Lemma~\ref{lem:mod2}, which proves the proposition.
\end{proof}

\begin{lemma}\label{lem:phidiff}
We have
\[
\frac{f_3^4}{f_6^2}
=
\frac{f_1^4}{f_2^2}
+4q\frac{f_1f_3f_{12}^3}{f_4f_6^2}.
\]
\end{lemma}

\begin{proof}
Multiplying \eqref{eq:d:f33f1} by $f_2^2/f_6^2$ and subtracting the
result from \eqref{eq:d:f13f3}, we obtain
\[
\frac{f_1^3}{f_3}
-\frac{f_2^2f_3^3}{f_1f_6^2}
=-4q\frac{f_2^2f_{12}^3}{f_4f_6^2}.
\]
Multiplication by $f_1f_3/f_2^2$ gives the desired identity.
\end{proof}

\begin{lemma}\label{lem:mod2final}
We have
\autocong*{\frac{f_3^6}{f_1^2}+q^2\frac{f_3^{24}}{f_1^8}+qf_1^4f_3^{12}+f_1^7f_3^3\equiv0\pmod2.}
\end{lemma}

\begin{proof}
Throughout this proof, all congruences are taken modulo $2$. By \eqref{eq:product-congruence-2} with $r=1$, we have $f_k^2\equiv f_{2k}$. Consequently, \eqref{eq:d:f1f3} gives
\autocong*{f_1f_3\equiv\frac{f_2f_{16}}{f_6f_8}+q\frac{f_6f_{48}}{f_2f_{24}}.}
Multiplying by $(f_1f_3)^2\equiv f_2f_6$, we obtain
\autocong[eq:m2a]{f_1^3f_3^3\equiv f_4f_8+qf_{12}f_{24}\equiv f_4^3+qf_{12}^3.}
After multiplying the asserted congruence by $f_1^8$, it remains to show that
\autocong*{f_1^6f_3^6+q^2f_3^{24}+qf_1^{12}f_3^{12}+f_1^{15}f_3^3\equiv0.}
By \eqref{eq:m2a}, $f_1^6f_3^6\equiv f_8^3+q^2f_{24}^3$ and $f_1^{12}f_3^{12}\equiv f_{16}^3+q^4f_{48}^3$. Moreover, since $f_1^{12}\equiv f_4^3$, \eqref{eq:m2a} gives
\autocong*{f_1^{15}f_3^3=f_1^{12}\cdot f_1^3f_3^3\equiv f_4^3\left(f_4^3+qf_{12}^3\right)=f_4^6+qf_4^3f_{12}^3\equiv f_8^3+q\left(f_{16}^3+q^4f_{48}^3\right),}
where, in the last step, we have used $f_4^6\equiv f_8^3$ and \eqref{eq:m2a} with $q$ replaced by $q^4$, namely $f_4^3f_{12}^3\equiv f_{16}^3+q^4f_{48}^3$.
Since $f_3^{24}\equiv f_{24}^3$, the left-hand side is congruent to
\autocong*{2\left(f_8^3+q^2f_{24}^3+q\left(f_{16}^3+q^4f_{48}^3\right)\right)\equiv0,}
which proves the lemma.
\end{proof}

\begin{proposition}\label{prop:period}
For all $n\geq0$, $\overline{t}\bigl(4^3(9n+6)\bigr)\equiv\overline{t}\bigl(4^2(9n+6)\bigr)\pmod{128}$.
\end{proposition}

\begin{proof}
Applying Lemma~\ref{lem:d2} to \eqref{eq:M} and extracting the terms $q^{2n}$, we obtain the intermediate congruence
\autocong[eq:ME]{
  \sum_{n\ge0}\overline{t}(288n+96)q^n
  \equiv -32 \frac{f_{6} f_{8}^{2}}{f_{1}^{2} f_{2} f_{3}^{2} f_{4}}
  + 32 \frac{f_{4} f_{6}^{2}}{f_{1} f_{2}^{2} f_{3}}
  - 48 \frac{f_{3}^{3} f_{8}^{2}}{f_{1} f_{2}^{2} f_{4}^{3}}
  + 64 \frac{f_{3} f_{6}}{f_{1}}
  - 56 \frac{f_{2}^{4} f_{3}^{4} f_{12}^{5}}{f_{6}^{4} f_{24}^{2}}
  + 64 f_{8}
  + 32 q \frac{f_{2} f_{24}^{2}}{f_{1}^{2} f_{3}^{2} f_{4} f_{6}}
  + 8 q \frac{f_{1}^{4} f_{6}^{4} f_{12}^{5}}{f_{2}^{4} f_{24}^{2}}
  + 64 q \frac{f_{2} f_{16} f_{24}}{f_{4} f_{6}}
  + 64 q \frac{f_{2} f_{6} f_{12} f_{16}}{f_{4}}
  + 32 q^{2} \frac{f_{1}^{2} f_{3}^{2} f_{6}^{2} f_{24}^{2}}{f_{12}}
  + 64 q^{2} f_{2} f_{6} f_{48} \pmod{128}.
}
Applying Lemma~\ref{lem:d2} once more, now to \eqref{eq:ME}, and extracting the terms $q^{2n+1}$, we obtain
\autocong[eq:A3]{
  \sum_{n\ge0}\overline{t}(576n+384)q^n
  \equiv 8 \frac{f_{3}^{4} f_{4}^{4} f_{6}^{5}}{f_{1}^{6} f_{2}^{6} f_{12}^{2}}
  - 48 \frac{f_{4}^{2} f_{6}^{3}}{f_{1}^{2} f_{2}^{4}}
  + 32 \frac{f_{1} f_{4}^{2} f_{6}^{2}}{f_{2} f_{3}}
  + 64 \frac{f_{1} f_{8} f_{12}}{f_{2} f_{3}}
  + 32 \frac{f_{1}^{2} f_{2}^{2} f_{12}^{2}}{f_{4}^{2} f_{6}}
  + 64 \frac{f_{2} f_{6} f_{12}}{f_{4}}
  + 32 q \frac{f_{1} f_{2} f_{24}^{2}}{f_{3} f_{4}^{2}}
  - 32 q \frac{f_{2}^{2} f_{24}^{2}}{f_{3}^{2} f_{6}}
  + 64 q f_{4} f_{12} f_{24} \pmod{128}.
}
Combining \eqref{eq:M} and \eqref{eq:A3}, we arrive at
\autocong[eq:X]{
  \sum_{n\ge0}\left(\overline{t}(4^3(9n+6))-\overline{t}(4^2(9n+6))\right)q^n
  \equiv 32 \frac{f_{1}^{2} f_{2}^{2} f_{12}^{2}}{f_{4}^{2} f_{6}}
  + 64 \frac{f_{2} f_{6} f_{12}}{f_{4}}
  - 32 q \frac{f_{2}^{2} f_{24}^{2}}{f_{3}^{2} f_{6}}
  + 64 \frac{f_{1} f_{4}^{2} f_{6}^{2}}{f_{2} f_{3}}
  + 8 \frac{f_{3}^{4} f_{4}^{4} f_{6}^{5}}{f_{1}^{6} f_{2}^{6} f_{12}^{2}}
  + 64 \frac{f_{1} f_{8} f_{12}}{f_{2} f_{3}}
  - 32 q f_{2}^{2} f_{3}^{2} f_{6} f_{12}^{2}
  + 56 \frac{f_{2}^{2} f_{3}^{4} f_{12}^{2}}{f_{1}^{6} f_{6}^{3}}
  - 32 \frac{f_{12}^{2}}{f_{1}^{2} f_{6}}
  + 64 \frac{f_{1} f_{3} f_{6} f_{8}}{f_{2}}
  + 64 \frac{f_{6} f_{12}}{f_{2}} \pmod{128}.
}

We regroup the terms on the right-hand side of \eqref{eq:X} as
\begin{align}
&32\left(\frac{f_1^2f_2^2f_{12}^2}{f_4^2f_6}-\frac{f_{12}^2}{f_1^2f_6}\right)
-32q\left(\frac{f_2^2f_{24}^2}{f_3^2f_6}+f_2^2f_3^2f_6f_{12}^2\right)+8\frac{f_3^4f_4^4f_6^5}{f_1^6f_2^6f_{12}^2}\nonumber\\
&\quad+56\frac{f_2^2f_3^4f_{12}^2}{f_1^6f_6^3}
+64\left(\frac{f_2f_6f_{12}}{f_4}+\frac{f_1f_4^2f_6^2}{f_2f_3}+\frac{f_1f_8f_{12}}{f_2f_3}+\frac{f_1f_3f_6f_8}{f_2}+\frac{f_6f_{12}}{f_2}\right).\label{eq:Xgroup}
\end{align}

By \eqref{eq:product-congruence-2} with $r=2$, we have
\[
f_1^4\equiv f_2^2,\quad
f_2^4\equiv f_4^2,\quad
f_3^4\equiv f_6^2,\quad
f_6^4\equiv f_{12}^2,\quad
f_{12}^4\equiv f_{24}^2\pmod4.
\]
It follows that
\begin{align}
\frac{f_1^2f_2^2f_{12}^2}{f_4^2f_6}
-\frac{f_{12}^2}{f_1^2f_6}
&=
\frac{f_{12}^2}{f_1^2f_4^2f_6}
\left(f_1^4f_2^2-f_4^2\right)
\equiv0\pmod4,
\label{eq:Xa}\\
\frac{f_2^2f_{24}^2}{f_3^2f_6}
+f_2^2f_3^2f_6f_{12}^2
&=
\frac{f_2^2}{f_3^2f_6}
\left(f_{24}^2+f_3^4f_6^2f_{12}^2\right)
\nonumber\\
&\equiv
2\frac{f_2^2f_{24}^2}{f_3^2f_6}\pmod4.
\label{eq:Xb}
\end{align}

On the other hand, \eqref{eq:product-congruence-2} with $r=1$
gives
\[
f_2\equiv f_1^2,\quad
f_4\equiv f_1^4,\quad
f_6\equiv f_3^2,\quad
f_8\equiv f_1^8,\quad
f_{12}\equiv f_3^4,\quad
f_{24}\equiv f_3^8\pmod2.
\]

Hence, using the above congruences, we obtain
\begin{equation}\label{eq:Xc}
\begin{aligned}
\frac{f_2^2f_{24}^2}{f_3^2f_6}
&\equiv f_1^4f_3^{12},\\
\frac{f_2f_6f_{12}}{f_4}
\equiv \frac{f_6f_{12}}{f_2}
&\equiv \frac{f_3^6}{f_1^2},\\
\frac{f_1f_4^2f_6^2}{f_2f_3}
\equiv \frac{f_1f_8f_{12}}{f_2f_3}
\equiv \frac{f_1f_3f_6f_8}{f_2}
&\equiv f_1^7f_3^3
\end{aligned}
\qquad\pmod{2}.
\end{equation}

In particular, the expression in parentheses in the last line
of \eqref{eq:Xgroup} is congruent to
\autocong*{2\frac{f_3^6}{f_1^2}+3f_1^7f_3^3 \equiv f_1^7f_3^3\pmod2.}

It remains to simplify the two terms in the second line of
\eqref{eq:Xgroup}. Replacing $q$ by $q^2$ in
Lemma~\ref{lem:phidiff} and multiplying by $f_4^2/f_2^4$, we get
\[
\frac{f_4^2f_6^4}{f_2^4f_{12}^2}
=
1+4q^2\frac{f_4^2f_6f_{24}^3}{f_2^3f_8f_{12}^2}.
\]
Using
\[
\frac{f_3^4f_4^4f_6^5}{f_1^6f_2^6f_{12}^2}
=
\frac{f_2^2f_3^4f_{12}^2}{f_1^6f_6^3}
\left(\frac{f_4^2f_6^4}{f_2^4f_{12}^2}\right)^2,
\]
we therefore obtain
\begin{align}
&8\frac{f_3^4f_4^4f_6^5}{f_1^6f_2^6f_{12}^2}
+56\frac{f_2^2f_3^4f_{12}^2}{f_1^6f_6^3}
\nonumber\\
&\quad=
64\frac{f_2^2f_3^4f_{12}^2}{f_1^6f_6^3}
+64q^2\frac{f_3^4f_4^2f_{24}^3}{f_1^6f_2f_6^2f_8}
+128q^4\frac{f_3^4f_4^4f_{24}^6}
{f_1^6f_2^4f_6f_8^2f_{12}^2}
\nonumber\\
&\quad\equiv
64\frac{f_3^6}{f_1^2}
+64q^2\frac{f_3^{24}}{f_1^8}
\pmod{128},
\label{eq:Xd}
\end{align}
where the last congruence follows from the product congruences
modulo $2$ used in \eqref{eq:Xc}.

Substituting \eqref{eq:Xa}--\eqref{eq:Xd} into \eqref{eq:Xgroup},
we conclude that the right-hand side of \eqref{eq:X} is congruent
modulo $128$ to
\autocong*{64\left( \frac{f_3^6}{f_1^2} +q^2\frac{f_3^{24}}{f_1^8} +qf_1^4f_3^{12} +f_1^7f_3^3 \right)\equiv0\pmod{128},}
by Lemma~\ref{lem:mod2final}. Thus
\[
\overline{t}\bigl(4^3(9n+6)\bigr)
\equiv
\overline{t}\bigl(4^2(9n+6)\bigr)\pmod{128},
\]
as required.
\end{proof}

\begin{proof}[Proof of Theorem~\ref{thm:1}]
Let $\alpha\geq2$. Since $4^{\alpha-2}\equiv1\pmod3$, we may set $n\to4^{\alpha-2}n+\frac{2(4^{\alpha-2}-1)}{3}$ in Proposition~\ref{prop:period}, because $9\left(4^{\alpha-2}n+\frac{2(4^{\alpha-2}-1)}{3}\right)+6=4^{\alpha-2}(9n+6)$. This gives
\[
\overline{t}\bigl(4^{\alpha+1}(9n+6)\bigr)\equiv\overline{t}\bigl(4^{\alpha}(9n+6)\bigr)\pmod{128},
\]
and therefore, for all $\alpha\geq2$,
\[
\overline{t}\bigl(4^{\alpha}(9n+6)\bigr)\equiv\overline{t}\bigl(4^{2}(9n+6)\bigr)\pmod{128}.
\]
Setting $n\to8n+7$ and using $9(8n+7)+6=72n+69$ and Proposition~\ref{prop:a2}, we obtain $\overline{t}\bigl(4^\alpha(72n+69)\bigr)\equiv\overline{t}\bigl(4^2(72n+69)\bigr)\equiv0\pmod{128}$ for all $\alpha\ge2$. Together with Propositions~\ref{prop:a0} and \ref{prop:a1}, this proves Theorem~\ref{thm:1}.
\end{proof}

\begin{corollary}\label{cor:thm1-mod384}
For all integers $\alpha,n\geq0$,
\[
\overline{t}\bigl(4^\alpha(72n+69)\bigr)\equiv0\pmod{384}.
\]
\end{corollary}

\begin{proof}
Bringmann, Dousse, Lovejoy and Mahlburg \cite[Corollary~3(2), Eq.~(10)]{BDLM} established that, for all integers $n\geq1$,
\[
\overline{t}(n)\equiv
\begin{cases}
(-1)^{r+1}, & \text{if }n=r^2\text{ for some }r\geq1,\\
0, & \text{otherwise}
\end{cases}
\pmod{3}.
\]
Indeed, by \eqref{eq:product-congruence-3} of Lemma~\ref{lem:product-congruence}, we have $f_3\equiv f_1^3\pmod3$, and hence, by \eqref{eq:gft} and Gauss's identity \cite[Equation~(2.2.12)]{An98},
\autocong[eq:mod3-theta]{\sum_{n\geq0}\overline{t}(n)q^n=\frac{f_3}{f_1f_2}\equiv\frac{f_1^2}{f_2}=1+2\sum_{r\geq1}(-1)^rq^{r^2}\pmod3.}
Consequently, $\overline{t}(n)\equiv0\pmod3$ whenever $n$ is not a perfect square.

Now $4^\alpha(72n+69)$ is a perfect square if and only if $72n+69$ is a perfect square, which is impossible since $72n+69\equiv5\pmod8$. Thus, by \eqref{eq:mod3-theta},
\begin{equation}\label{eq:mod3-ours}
\overline{t}\bigl(4^\alpha(72n+69)\bigr)\equiv0\pmod3.
\end{equation}
Since $\gcd(3,128)=1$, combining \eqref{eq:mod3-ours} with Theorem~\ref{thm:1} completes the proof.
\end{proof}

\section{Proof of Theorem~\ref{thm:2}}\label{sec:proof_thm:2}

In order to prove the general result of Theorem~\ref{thm:2}, we first establish the following specific congruence.

\begin{proposition}\label{prop:4836}
We have
\autocong[eq:t48]{\sum_{n\ge0}\overline{t}(48n+36)q^n\equiv 8q \frac{f_8f_{12}f_{24}}{f_2}\pmod{16}.}
\end{proposition}

\begin{proof}
Taking modulo $16$ on \eqref{eq:HAB} and using \eqref{eq:product-congruence-2}, we find
\autocong[eq:t12]{
  \sum_{n\ge0}\overline{t}(12n)q^n
  \equiv \frac{f_2^{15}f_3^{24}}{f_1^{30}f_6^{8}f_{12}^{2}}
  +8q \frac{f_2^{15}f_3^{21}f_{12}}{f_1^{29}f_4f_6^{8}}
  \equiv \frac{f_1^2}{f_2}\cdot\frac{f_3^8}{f_{12}^2}
  +8q \frac{f_1f_3f_{24}}{f_4}\pmod{16}.
}
Here, for the second term of \eqref{eq:HAB}, we have also used $-8\equiv8\pmod{16}$. We note that \eqref{eq:t12} is equivalent modulo $16$ to \cite[Eq.~(7.1)]{Zh}.

Squaring \eqref{eq:d:f14} with $q$ replaced by $q^3$ gives 
\autocong[eq:f38]{\frac{f_3^8}{f_{12}^2}\equiv\frac{f_{12}^{18}}{f_6^{4}f_{24}^{8}}-8q^3f_{12}^6\pmod{16}.}
Substituting \eqref{eq:f38}, \eqref{eq:d:f1sq} and \eqref{eq:d:f1f3} into \eqref{eq:t12}, extracting all terms of $q^{2n+1}$, dividing by $q$, setting $q^2$ to $q$, and then applying \eqref{eq:product-congruence-2}, we derive
\autocong[eq:t24]{
  \sum_{n\ge0}\overline{t}(24n+12)q^n
  \equiv -2 \frac{f_6^{18}f_8^2}{f_3^{4}f_4f_{12}^{8}}
  -8q \frac{f_4^{5}f_6^{6}}{f_2^{2}f_8^{2}}
  +8 \frac{f_1f_3f_4f_6^{3}}{f_2f_{12}}\pmod{16}.
}
Substituting \eqref{eq:d:f1i4} with $q$ replaced by $q^3$, together with \eqref{eq:d:f1f3}, into \eqref{eq:t24}, extracting all terms of $q^{2n+1}$ and then applying \eqref{eq:product-congruence-2}, we obtain
\autocong*{
  \sum_{n\geq0}\overline{t}(48n+36)q^{2n+1}
  \equiv -8q^3\frac{f_6^{8}f_8^{2}f_{24}^{4}}{f_4f_{12}^{6}}
  -8q\frac{f_4^{5}f_6^{6}}{f_2^{2}f_8^{2}}
  -8q\frac{f_4^{5}f_6^{4}f_{24}^{2}}{f_2^{2}f_8^{2}f_{12}^{3}}
  \equiv -8q^3\frac{f_{16}f_{24}f_{48}}{f_4}
  -8q f_{12}f_{24}
  -8q \frac{f_{48}}{f_{12}}
  \equiv -8q^3\frac{f_{16}f_{24}f_{48}}{f_4}
  -16q f_{12}f_{24}
  \equiv 8q^3\frac{f_{16}f_{24}f_{48}}{f_4}\pmod{16},
}
where, in the third step, we have used $f_{48}/f_{12}\equiv f_{12}^3\equiv f_{12}f_{24}\pmod2$, and, in the last step, $-8\equiv8\pmod{16}$. Dividing by $q$ and setting $q^2$ to $q$ gives \eqref{eq:t48}.
\end{proof}

\begin{proof}[Proof of Theorem~\ref{thm:2}]
The right-hand side of \eqref{eq:t48} has no terms of $q^{2n}$, hence
\begin{equation}\label{eq:96-36}
\overline{t}(96n+36)\equiv0\pmod{16}.
\end{equation}
For $\alpha\geq0$, setting $n\to9^\alpha n+\frac{3(9^\alpha-1)}{8}$ in \eqref{eq:96-36} and noting $9^\alpha\equiv1\pmod8$ gives
\[
\overline{t}\bigl(9^\alpha(96n+36)\bigr)\equiv0\pmod{16}.
\]
This completes the proof of Theorem~\ref{thm:2}.
\end{proof}

\section{Proof of Theorem~\ref{thm:3}}\label{sec:proof_thm:3}

\begin{proof}[Proof of Theorem~\ref{thm:3}]
The case $\alpha=0$ follows from Lin et al.~\cite[Theorem~1.2]{LLWX}. For $\alpha\geq1$, Zhang~\cite[Theorem~4, Eq.~(6)]{Zh81} proved that
\autocong*{
  \sum_{m\geq0}\overline{t}\bigl(4^{2\alpha}(8m+5)\bigr)q^m
  \equiv72\,\frac{f_1f_2^4f_6^2}{f_3^2}+54q\,\frac{f_2^{26}}{f_1^{13}}\pmod{81}.
}
Reducing this congruence modulo $27$, we obtain
\autocong[eq:zhangmod27]{\sum_{m\geq0}\overline{t}\bigl(4^{2\alpha}(8m+5)\bigr)q^m \equiv18\,\frac{f_1f_2^4f_6^2}{f_3^2}\pmod{27}.}
Writing
\[
\sum_{m\geq0}c(m)q^m:=\frac{f_1f_2^4f_6^2}{f_3^2},
\]
we first show that, for all $m\geq0$,
\begin{equation}\label{eq:aux}
c(9m+8)\equiv0\pmod3\qquad\text{and}\qquad c(9m+5)\equiv c(m)\pmod3.
\end{equation}

By \eqref{eq:product-congruence-3} of Lemma~\ref{lem:product-congruence} with $r=1$, we have
\autocong*{f_2^3\equiv f_{6}\pmod3.}
Therefore,
\autocong*{
  \frac{f_1f_2^4f_6^2}{f_3^2}\equiv\frac{f_1f_2f_6^3}{f_3^2}\equiv\frac{f_1f_2f_{18}}{f_3^2}
  \equiv f_1f_2\,\frac{f_3f_{18}}{f_9}\pmod3.
}
Multiplying \eqref{eq:d:t1} and \eqref{eq:d:t2} of Lemma~\ref{lem:d3}, we obtain
\[
f_1f_2=\frac{f_6f_9^4}{f_3f_{18}^2}-qf_9f_{18}-2q^2\,\frac{f_3f_{18}^4}{f_6f_9^2},
\]
which, on substitution into the preceding congruence, gives
\autocong*{\frac{f_1f_2^4f_6^2}{f_3^2}\equiv\frac{f_6f_9^3}{f_{18}}-qf_3f_{18}^2-2q^2\,\frac{f_3^2f_{18}^5}{f_6f_9^3}\pmod3.}
On the right-hand side,  the powers $q^{3m+2}$ arise solely from the third term. Extracting these, dividing by $q^2$, replacing $q^3$ by $q$, and using $f_3^3\equiv f_9\pmod3$, we obtain
\autocong[eq:c3m2]{\sum_{m\geq0}c(3m+2)q^m\equiv-2\,\frac{f_1^2f_6^5}{f_2f_9}\pmod3.}
Applying the $3$-dissection \eqref{eq:d:t1} of Lemma~\ref{lem:d3} to \eqref{eq:c3m2}, we obtain
\autocong[eq:c3m2c]{\sum_{m\geq0}c(3m+2)q^m\equiv-2\,\frac{f_6^5f_9}{f_{18}}+4q\,\frac{f_3f_6^4f_{18}^2}{f_9^2}\pmod3.}
There is no power $q^{3m+2}$ on the right-hand side. Comparing coefficients of $q^{3m+2}$ in \eqref{eq:c3m2c} therefore gives
\[
c(9m+8)\equiv0\pmod3.
\]
Extracting instead the coefficients of $q^{3m+1}$ in \eqref{eq:c3m2c}, dividing by $q$, replacing $q^3$ by $q$, and using $4\equiv1\pmod3$, we get
\autocong*{\sum_{m\geq0}c(9m+5)q^m\equiv\frac{f_1f_2^4f_6^2}{f_3^2}\pmod3,}
that is, $c(9m+5)\equiv c(m)\pmod3$. This establishes \eqref{eq:aux}.

For fixed $n\geq0$ and each $\beta\geq0$, put
\begin{equation}\label{eq:Mbeta}
M_\beta:=\frac{9^{\beta}(72n+69)-5}{8},
\end{equation}
so that $8M_\beta+5=9^{\beta}(72n+69)$. In particular $M_0=9n+8$, and from \eqref{eq:Mbeta} one checks directly that
\[
M_\beta=9M_{\beta-1}+5\qquad(\beta\geq1).
\]
It follows from \eqref{eq:aux} that
\[
c(M_\beta)\equiv c(M_0)\equiv0\pmod3
\]
for every $\beta\geq0$. Taking the coefficient of $q^{M_\beta}$ in \eqref{eq:zhangmod27} now gives
\[
\overline{t}\bigl(4^{2\alpha}9^{\beta}(72n+69)\bigr)\equiv18\,c(M_\beta)\equiv0\pmod{27}
\]
for all $\alpha\geq1$ and $\beta,n\geq0$. This completes the proof.
\end{proof}

\section{Proof of Theorem~\ref{thm:4}}\label{sec:proof_thm:4}


\begin{proof}[Proof of Theorem~\ref{thm:4}]
Zhang \cite[Eq. (7.13)]{Zh} obtained
\autocong*{\sum_{n\geq0}\overline{t}(48n+24)q^n \equiv 8\frac{f_8^2}{f_4} +12qf_{12}^2f_6^2\frac{f_2}{f_1^2} \pmod{16}.}
Reducing this identity modulo $8$ and applying Lemma~\ref{lem:product-congruence}, we have
\[
f_1^2\equiv f_2\pmod 2,
\qquad
f_6^2\equiv f_{12}\pmod 2,
\]
and hence
\autocong*{\sum_{n\geq0}\overline{t}(48n+24)q^n \equiv4qf_{12}^3\pmod 8.}
Replacing $q$ by $q^{12}$ in Jacobi's identity \eqref{eq:jacobi-identity} gives
\[
f_{12}^3
=\sum_{r\geq0}(-1)^r(2r+1)q^{6r(r+1)}.
\]
Therefore,
\autocong*{\sum_{n\geq0}\overline{t}(48n+24)q^n \equiv 4\sum_{r\geq0}q^{6r^2+6r+1} \pmod 8.}
Comparing coefficients gives
\begin{equation}\label{eq:thm4-basic}
\overline{t}(48n+24)\equiv
\begin{cases}
4\pmod 8, & n=6r^2+6r+1\ \text{for some }r\geq0,\\
0\pmod 8, & \text{otherwise}.
\end{cases}
\end{equation}

We next establish the invariance under powers of $4$. The generating function in \cite[Eq. (7.12)]{Zh} is
\autocong*{
  \sum_{n\geq0}\overline{t}(24n)q^n
  \equiv
  \frac{f_4^5f_6^2}{f_2^2f_8^2}\frac{1}{f_3^4}
  +8q\left(\frac{f_3^3}{f_1}\right)^3
  \pmod{16}.
}
Consequently,
\autocong*{\sum_{n\geq0}\overline{t}(24n)q^n \equiv \frac{f_4^5f_6^2}{f_2^2f_8^2f_3^4} \pmod 8.}
Zhang also proved in \cite[Eq. (8.14)]{Zh} that
\autocong*{
  \sum_{n\geq0}\overline{t}(4^2\cdot6n)q^n
  \equiv
  \frac{f_3^4f_6^6}{f_{12}^4}\frac{f_4^5}{f_2^2f_8^2}
  +8qf_3^9\frac{f_1}{f_2^2}
  +8q^2f_{12}^3\frac{f_8^2}{f_4}
  \pmod{16}.
}
It follows that
\autocong*{\sum_{n\geq0}\overline{t}(96n)q^n \equiv \frac{f_3^4f_4^5f_6^6}{f_2^2f_8^2f_{12}^4} \pmod 8.}
Lemma~\ref{lem:product-congruence} gives
\[
f_3^8\equiv f_6^4\pmod 8,
\qquad
f_6^8\equiv f_{12}^4\pmod 8.
\]
Thus
\autocong*{\frac{f_3^4f_4^5f_6^6}{f_2^2f_8^2f_{12}^4} \equiv \frac{f_4^5f_6^2}{f_2^2f_8^2f_3^4} \pmod 8,}
and comparison of coefficients gives
\[
\overline{t}(4\cdot24n)\equiv\overline{t}(24n)\pmod 8.
\]
Iteration and the substitution $n\mapsto2n+1$ yield
\[
\overline{t}\bigl(4^\alpha(48n+24)\bigr)
\equiv\overline{t}(48n+24)\pmod 8.
\]

We also need the following congruence due to Zhang \cite[Eq. (7.9)]{Zh}:
\[
\overline{t}(9\cdot12n)\equiv\overline{t}(12n)\pmod{16}.
\]
Iterating this congruence and taking $n=2\cdot4^\alpha(2N+1)$, we obtain
\begin{equation}\label{eq:thm4-stability}
\overline{t}\bigl(4^\alpha9^\beta(48N+24)\bigr)
\equiv\overline{t}(48N+24)\pmod 8
\end{equation}
for all $\alpha,\beta,N\geq0$.

Let $m$ be a positive integer satisfying $\gcd(m,6)=1$. Then $m^2\equiv1\pmod{24}$, and
\[
N=m^2n+\frac{m^2-1}{2}
\]
is a nonnegative integer satisfying
\[
m^2(48n+24)=48N+24,
\qquad
6N+3=m^2(6n+3).
\]
Moreover,
\[
n=6r^2+6r+1
\quad\Longleftrightarrow\quad
6n+3=(6r+3)^2.
\]
Since multiplication by $m^2$ does not change whether an integer is a square, $N$ is of the form $6s^2+6s+1$ if and only if $n$ is of the form $6r^2+6r+1$. Combining \eqref{eq:thm4-basic} and \eqref{eq:thm4-stability}, we obtain
\[
\overline{t}\bigl(4^\alpha9^\beta m^2(48n+24)\bigr)
\equiv
\begin{cases}
4\pmod 8, & n=6r^2+6r+1\ \text{for some }r\geq0,\\
0\pmod 8, & \text{otherwise}.
\end{cases}
\]

Let $p\geq5$ be prime and $1\leq j\leq p-1$. Put
\[
u=p^2n+pj+\frac{p^2-1}{2}.
\]
Then
\[
48p^2n+48pj+24p^2=48u+24
\]
and
\[
6u+3=p(6pn+6j+3p).
\]
The second factor is not divisible by $p$, because
\[
6pn+6j+3p\equiv6j\not\equiv0\pmod p.
\]
Hence $p$ occurs to an odd power in the prime factorization of $6u+3$, so $6u+3$ is not a square. The first assertion and \eqref{eq:thm4-stability} now give
\[
\overline{t}\bigl(4^\alpha9^\beta m^2
 (48p^2n+48pj+24p^2)\bigr)
\equiv0\pmod 8.
\]

Finally, suppose that
\[
\left(\frac{6j+3}{p}\right)=-1
\]
and put $v=pn+j$. If $6v+3$ were a square, then its reduction modulo $p$ would also be a quadratic residue. However,
\[
6v+3\equiv6j+3\pmod p,
\]
contrary to the assumed Legendre-symbol condition. Thus $v$ is not of the form $6r^2+6r+1$, and consequently
\[
\overline{t}\bigl(4^\alpha9^\beta m^2
 (48pn+48j+24)\bigr)
\equiv0\pmod 8.
\]
\end{proof}

\section{Proof of Theorem~\ref{thm:5}}\label{sec:proof_thm:5}


\begin{proof}[Proof of Theorem~\ref{thm:5}]
Zhang established \cite[Eq. (8.2)]{Zh} that
\autocong*{
  \sum_{n\geq0}\overline{t}(12n+6)q^n
  \equiv
  2\frac{f_{12}}{f_3}\frac{f_1^2}{f_2}
  \frac{f_2^2}{f_1}\frac{f_2^2}{f_4}
  +12q\frac{f_3^2f_{12}^3}{f_6}\frac{f_4}{f_2^2}
  \pmod{16}.
}
Taking $r=1$ in \eqref{eq:product-congruence-2}, we have
\[
f_3^2\equiv f_6\pmod2,
\qquad
f_2^2\equiv f_4\pmod2.
\]
Hence
\autocong*{\frac{f_3^2}{f_6}\frac{f_4}{f_2^2}\equiv1\pmod2.}
Reducing the preceding generating function modulo $8$, we obtain
\autocong*{\sum_{n\geq0}\overline{t}(12n+6)q^n \equiv 2\frac{f_2^3f_{12}}{f_4}\frac{f_1}{f_3} +4qf_{12}^3 \pmod8.}
Substituting the $2$-dissection \eqref{eq:d:f1f3ratio}, extracting the terms involving even powers of $q$, and replacing $q^2$ by $q$, we find
\autocong*{\sum_{n\geq0}\overline{t}(24n+6)q^n \equiv 2\frac{f_1^4f_6f_8f_{12}^2} {f_2f_3^2f_4f_{24}} \pmod8.}
Taking $r=2$ in \eqref{eq:product-congruence-2} gives
\autocong*{f_1^4\equiv f_2^2\pmod4.}
It follows that
\autocong*{\sum_{n\geq0}\overline{t}(24n+6)q^n \equiv 2\frac{f_2f_6f_8f_{12}^2} {f_3^2f_4f_{24}} \pmod8.}

Replacing $q$ by $q^3$ in \eqref{eq:d:f1isq}, we have
\[
\frac{1}{f_3^2}
=
\frac{f_{24}^5}{f_6^5f_{48}^2}
+2q^3\frac{f_{12}^2f_{48}^2}{f_6^5f_{24}}.
\]
Substituting this identity into the preceding congruence, extracting the even powers of $q$, and replacing $q^2$ by $q$, we obtain
\autocong*{\sum_{n\geq0}\overline{t}(48n+6)q^n \equiv 2\frac{f_1f_4f_6^2f_{12}^4} {f_2f_3^4f_{24}^2} \pmod8.}
Another application of \eqref{eq:product-congruence-2}, with $r=2$, gives
\[
f_3^4\equiv f_6^2\pmod4,
\qquad
f_{12}^4\equiv f_{24}^2\pmod4.
\]
Therefore,
\autocong*{\sum_{n\geq0}\overline{t}(48n+6)q^n \equiv 2\frac{f_1f_4}{f_2} \pmod8.}
Using \eqref{eq:psi-minus}, we arrive at
\autocong*{\sum_{n\geq0}\overline{t}(48n+6)q^n \equiv 2\psi(-q) = 2\sum_{r\in\mathbb Z}(-1)^r q^{2r^2-r} \pmod8.}
Comparing coefficients gives
\begin{equation}\label{eq:thm5-basic}
\overline{t}(48n+6)\equiv
\begin{cases}
2(-1)^r, & \text{if }n=2r^2-r\text{ for some }r\in\mathbb Z,\\
0,       & \text{otherwise}
\end{cases}
\pmod8.
\end{equation}
Let $m$ be a positive odd integer and put
\[
N=m^2n+\frac{m^2-1}{8}.
\]
Since $m^2\equiv1\pmod8$, the number $N$ is a nonnegative integer. Moreover,
\[
m^2(48n+6)=48N+6
\]
and
\[
8N+1=m^2(8n+1).
\]
The identity
\[
8n+1=(4r-1)^2
\]
is equivalent to $n=2r^2-r$. Since every odd integer $t$ satisfies $t\equiv\pm1\pmod4$, it can be written as $t=\pm(4r-1)$ for some $r\in\mathbb Z$. Hence $n$ is of the form $2r^2-r$ if and only if $8n+1$ is a perfect square. Since $8N+1=m^2(8n+1)$ and multiplication by $m^2$ does not change whether an integer is a perfect square, $N$ is of the form $2s^2-s$ if and only if $n$ is of the form $2r^2-r$.

Suppose that $n=2r^2-r$. Define
\[
s=
\begin{cases}
\dfrac{1-m}{4}+mr, & m\equiv1\pmod4,\\[6pt]
\dfrac{m+1}{4}-mr, & m\equiv-1\pmod4.
\end{cases}
\]
Then
\[
4s-1=
\begin{cases}
m(4r-1),  & m\equiv1\pmod4,\\
-m(4r-1), & m\equiv-1\pmod4,
\end{cases}
\]
and hence $N=2s^2-s$. A direct calculation in the two residue classes of $m$ modulo $4$ gives
\[
s\equiv r+\frac{m^2-1}{8}\pmod2.
\]
Applying \eqref{eq:thm5-basic} with $n$ replaced by $N$, we obtain
\[
\overline{t}\bigl(m^2(48n+6)\bigr)
\equiv
\begin{cases}
2(-1)^{ r+(m^2-1)/8},
   & \text{if }n=2r^2-r\text{ for some }r\in\mathbb Z,\\
0, & \text{otherwise}
\end{cases}
\pmod8.
\]

Let $p\geq3$ be a prime and $1\leq j\leq p-1$. Set
\[
u=p^2n+pj+\frac{p^2-1}{8}.
\]
As $p^2\equiv1\pmod8$, the number $u$ is a nonnegative integer, and
\[
48p^2n+48pj+6p^2=48u+6.
\]
Furthermore,
\[
8u+1=p(8pn+8j+p).
\]
Since
\[
8pn+8j+p\equiv8j\not\equiv0\pmod p,
\]
the $p$-adic valuation of $8u+1$ is odd. Thus $8u+1$ is not a square, and the zero case of the residue formula above gives
\[
\overline{t}\bigl(m^2(48p^2n+48pj+6p^2)\bigr)
\equiv0\pmod8.
\]

Finally, suppose that
\[
\left(\frac{8j+1}{p}\right)=-1
\]
and put $v=pn+j$. We have
\[
8v+1\equiv8j+1\pmod p.
\]
If $8v+1$ were a square, then $8j+1$ would be a quadratic residue modulo $p$, contrary to the assumed Legendre-symbol condition. Hence $v$ is not of the form $2r^2-r$, and the zero case gives
\[
\overline{t}\bigl(m^2(48pn+48j+6)\bigr)
\equiv0\pmod8.
\]
\end{proof}

We conclude this section by determining the residues modulo~$24$ of the expressions occurring in Theorems~\ref{thm:4} and~\ref{thm:5}. To this end, we appeal to the characterization of $\overline{t}(n)$ modulo~$3$ due to Bringmann, Dousse, Lovejoy and Mahlburg \cite[Corollary~3(2)]{BDLM}, which was also employed in the proof of Corollary~\ref{cor:thm1-mod384}.

\begin{proposition}\label{prop:mod24}
Let $\alpha,\beta$ and $n$ be nonnegative integers.
\begin{enumerate}
\item[(i)] If $m$ is a positive integer satisfying $\gcd(m,6)=1$, then
\[
\overline{t}\bigl(4^\alpha9^\beta m^2(48n+24)\bigr)\equiv
\begin{cases}
12, & \text{if }n=6r^2+6r+1\ (r\geq0),\\
0, & \text{otherwise}
\end{cases}
\pmod{24}.
\]

\item[(ii)] If $m$ is a positive odd integer, then
\[
\overline{t}\bigl(m^2(48n+6)\bigr)\equiv
\begin{cases}
-6(-1)^{r+\frac{m^2-1}{8}}, & \text{if }n=2r^2-r\ (r\in\mathbb Z),\\
0, & \text{otherwise}
\end{cases}
\pmod{24}.
\]
\end{enumerate}
\end{proposition}

\begin{proof}
Since
\[
48n+24=2^3\cdot3(2n+1)\qquad\text{and}\qquad48n+6=2\cdot3(8n+1),
\]
neither $48n+24$ nor $48n+6$ is a perfect square. Moreover, multiplication by a nonzero perfect square preserves this property. Consequently, by \eqref{eq:mod3-theta}, we obtain
\begin{align*}
\overline{t}\bigl(4^\alpha9^\beta m^2(48n+24)\bigr)&\equiv0\pmod3,\\
\overline{t}\bigl(m^2(48n+6)\bigr)&\equiv0\pmod3.
\end{align*}
Combining these congruences with Theorems~\ref{thm:4} and~\ref{thm:5}, respectively, and noting that
\[
12\equiv4\pmod8\qquad\text{and}\qquad-6\equiv2\pmod8,
\]
the desired results follow from the Chinese remainder theorem.
\end{proof}

Taking $\alpha=\beta=0$ and $m=1$ in Proposition~\ref{prop:mod24}(i), we obtain
\[
\overline{t}(48n+24)\equiv
\begin{cases}
12, & \text{if }n=6r^2+6r+1\text{ for some }r\geq0,\\
0, & \text{otherwise}
\end{cases}
\pmod{24},
\]
which refines the congruence of Hirschhorn and Sellers \cite[Theorem~1.4, Eq. (7)]{HiSe}.

Furthermore, the vanishing cases of Proposition~\ref{prop:mod24} yield the following immediate consequence.

\begin{corollary}\label{cor:mod24}
Under the respective hypotheses of Theorems~\ref{thm:4} and~\ref{thm:5}, all four infinite families of congruences involving the prime $p$ hold modulo~$24$.
\end{corollary}

\begin{proof}
In each of the four families, the argument of $\overline{t}$ is of the form $4^\alpha9^\beta m^2(48u+24)$ or $m^2(48u+6)$ for some integer $u\geq0$, as shown in the proofs of Theorems~\ref{thm:4} and~\ref{thm:5}. As noted in the proof of Proposition~\ref{prop:mod24}, such an integer is not a perfect square, so the corresponding value of $\overline{t}$ is divisible by $3$ by \eqref{eq:mod3-theta}. Since it is also divisible by $8$ by Theorems~\ref{thm:4} and~\ref{thm:5}, and $\gcd(3,8)=1$, it is divisible by $24$.
\end{proof}

\section{Concluding Remarks}\label{sec:conc}

Lin, Liu, Wang and Xiao \cite[Theorem~1.2]{LLWX} established
\[
\overline{t}\bigl(9^\beta(72n+69)\bigr)\equiv0\pmod{27}\qquad(\beta,n\geq0),
\]
while Zhang \cite[Theorem~1.2]{Zh} established the same family modulo $64$. Since $27$ and $64$ are coprime, these two congruences together give
\begin{equation}\label{eq:older-1728}
\overline{t}\bigl(9^\beta(72n+69)\bigr)\equiv0\pmod{1728}\qquad(\beta,n\geq0).
\end{equation}
Theorem~\ref{thm:3} gives divisibility by $27$ even after the argument is multiplied by $4^{2\alpha}$. For even and odd powers of $4$, respectively, we propose the following congruences.

\begin{conjecture}\label{conj:mixed72}
For all integers $\alpha,\beta,n\geq0$,
\begin{align}
\overline{t}\bigl(4^{2\alpha}9^{\beta}(72n+69)\bigr)&\equiv0\pmod{128},\label{eq:mod128part}\\
\overline{t}\bigl(4^{2\alpha+1}9^{\beta}(72n+69)\bigr)&\equiv0\pmod{31104}.\label{eq:mixed31104}
\end{align}
\end{conjecture}

A proof of the congruence modulo $128$ in \eqref{eq:mod128part} above would therefore yield, by the Chinese remainder theorem,
\begin{equation}\label{eq:mixed3456}
\overline{t}\bigl(4^{2\alpha}9^{\beta}(72n+69)\bigr)\equiv0\pmod{3456}
\end{equation}
for all integers $\alpha,\beta,n\geq0$. The case $\beta=0$ already follows from Theorems~\ref{thm:1} and~\ref{thm:3}. For $\alpha=0$, \eqref{eq:mixed3456} would double the modulus in \eqref{eq:older-1728}.

Taking $\alpha=0$ and replacing $n$ by $3n$ in Zhang's congruence~\cite[Theorem~3, Eq.~(5)]{Zh81} gives $\overline{t}(96n+20)\equiv0\pmod{81}$. We conjecture that the modulus can be raised to $729$.

\begin{conjecture}\label{conj:96n20}
For all integers $n\geq0$,
\[
\overline{t}(96n+20)\equiv0\pmod{729}.
\]
\end{conjecture}

The three progressions in the next conjecture have the form $7^2(7n+j)$, where $j$ runs through the quadratic nonresidues $3$, $5$ and $6$ modulo $7$.

\begin{conjecture}\label{conj:343}
For all integers $n\geq0$ and $r\in\{147,245,294\}$,
\[
\overline{t}(343n+r)\equiv0\pmod{81}.
\]
\end{conjecture}

We next consider the effect of multiplying the argument of $\overline{t}$ by successive powers of $9$ or $4$.

\begin{conjecture}\label{conj:global9}
For all integers $n,\alpha\geq0$,
\[
\overline t(9^{\alpha+1}n)\equiv\overline t(9^\alpha n)\pmod{M_3(\alpha)},
\qquad
M_3(\alpha)=
\begin{cases}
9,&\alpha=0,\\
27,&\alpha=1,\\
3^{\alpha+3},&\alpha\geq2.
\end{cases}
\]
\end{conjecture}

\begin{conjecture}\label{conj:fouradic72}
For $X=72n+69$ and every integer $\alpha\geq0$,
\[
\overline t(4^{\alpha+1}X)\equiv\overline t(4^\alpha X)\pmod{M_2(\alpha)},
\qquad
M_2(\alpha)=
\begin{cases}
1024,&\alpha=0,1,\\
2^{2\alpha+8},&\alpha\geq2.
\end{cases}
\]
\end{conjecture}

\begin{conjecture}\label{conj:affine9}
For $Y=96n+84$ and all integers $n,\alpha\geq0$,
\[
\overline t(9^{\alpha+1}Y)\equiv\overline t(9^\alpha Y)
\pmod{3^{2\alpha+8}}.
\]
\end{conjecture}

There are numerous other congruences that the $\overline{t}(n)$ function seems to satisfy. We mention a few more that we were able to find, but did not try to prove.
    
\begin{conjecture}\label{conj:mod512}
For each $B\in\{1365,2373,2877\}$ and every integer $n\geq0$,
\[
\overline t(3528n+B)\equiv0\pmod{512}.
\]
\end{conjecture}

\begin{conjecture}\label{conj:odd243}
For every odd integer $m\geq1$ and every integer $n\geq0$,
\[
\overline t\bigl(m^2(288n+276)\bigr)\equiv0\pmod{243}.
\]
\end{conjecture}

\begin{conjecture}\label{conj:primev3}
For every prime $p\equiv5\pmod6$, every integer $1\leq j\leq p-1$, and every integer $n\geq0$,
\[
\overline t(p^4n+p^3j)\equiv0
\pmod{3^{\,2+v_3(p+1)}},
\]
where $v_3(p+1)$ denotes the exponent of $3$ in $p+1$.
\end{conjecture}

\begin{conjecture}\label{conj:square25}
For each $r\in\{11,14\}$, every positive integer $m$, and every integer $n\geq0$,
\[
\overline t\bigl(375m^2(15n+r)\bigr)\equiv0\pmod{25}.
\]
\end{conjecture}

\begin{conjecture}\label{conj:nonlinear-squares}
For every positive integer $m$,
\begin{align*}
\overline t(69m^2)&\equiv0\pmod{128},\\
\overline t(141m^2)&\equiv0\pmod{256},\\
\overline t(861m^2)&\equiv0\pmod{1024},\\
\overline t(2157m^2)&\equiv0\pmod{2048}.
\end{align*}
\end{conjecture}

\subsection*{Declarations} The authors make the following declarations.
\begin{enumerate}
\item The first two authors are supported by a Start-Up Grant from Ahmedabad University (Reference No.~URBSASI24A5). The third author is supported by a Junior Research Fellowship from the ANRF via a Core Research Grant (File
No.~CRG/2023/002698).
    \item The authors declare no conflicts of interest.
    \item The authors have no relevant financial or non-financial interests to disclose.
    \item There are no datasets associated with this study.
    \item All authors contributed to the proofs and to the final writing of the manuscript.
    \item All authors read and approved the final manuscript.
\end{enumerate}

\end{document}